\documentclass[runningheads]{llncs}
\usepackage{amsmath,amssymb,graphicx,booktabs,microtype}
\usepackage[hidelinks]{hyperref}
\hypersetup{pdftitle={Decision-Focused Corrections to Statistical Forecasts},pdfauthor={Ayda Moraveji and Louis-Martin Rousseau},pdfsubject={CPAIOR short paper}}
\graphicspath{{figures/}}
\newcommand{\R}{\mathbb R}
\newcommand{\Reg}{\operatorname{Reg}}

\newcommand{\Loss}{\mathcal L}
\begin{document}
\title{Decision-Focused Corrections to Statistical Forecasts}
\titlerunning{Decision-Focused Corrections to Statistical Forecasts}
\author{Ayda Moraveji\inst{1,2} \and Louis-Martin Rousseau\inst{2}}
\authorrunning{A. Moraveji and L.-M. Rousseau}
\institute{University of Waterloo, Waterloo, Canada\\
\email{amoraveji@uwaterloo.ca}
\and
Polytechnique Montr\'eal, Montr\'eal, Canada\\
\email{louis-martin.rousseau@polymtl.ca}}
\maketitle

\begin{abstract}
Forecasts used in optimization often serve two purposes: they guide decisions and help planners anticipate their costs. Decision-focused learning can improve the first while weakening the second, since predictions that induce good decisions may not be accurate estimates. We study how to reconcile these uses by learning an affine correction to a fixed statistical predictor. A penalty controls departures from this reference, allowing the planner to explore the trade-off between forecast fidelity and decision quality. Experiments on energy scheduling and knapsack show that, compared with direct Smart Predict-then-Optimize (SPO+) training, these corrections attain similar or lower mean regret and incur smaller aggregate losses against the statistical baseline. The energy experiments also show how corrections keep average prices close to the statistical reference while reshaping within-day incentives for scheduling. Separating benefits from losses explains how average performance can improve even when gains remain concentrated. Learning the adjustment explicitly therefore helps identify what is gained, and what is changed, when forecasts are adapted for optimization.
\end{abstract}

\section{Introduction}
We consider planning settings in which forecasts are used both to select decisions and to estimate their costs. Energy scheduling provides a concrete example~\cite{ifrim2012}: predicted electricity prices guide the timing of jobs, but they also allow a planner to anticipate operating expenses. Decision-focused learning addresses the first use by accounting for how prediction errors affect the schedule~\cite{donti2017,wilder2019}. Yet a prediction that selects a good schedule may not accurately estimate the price that will be paid. A model can therefore improve decisions while becoming less useful as a source of information for the planner.

These two uses motivate keeping the statistical forecast explicit when learning for decisions. We retain a predictor trained to minimize mean squared error (MSE) as a fixed reference and learn an affine additive correction to its outputs. Training combines the Smart Predict-then-Optimize (SPO+) loss~\cite{elmachtoub2022,mandi2024} with a quadratic penalty on the correction. The loss encourages adjustments that improve decisions, while the penalty controls departures from the original forecast. Its weight lets planners explore this trade-off on validation data.

Keeping a statistical reference connects this approach to earlier prediction--decision trade-offs. Directed regression combines least-squares coefficients with estimates fitted to empirical decision loss for quadratic decision problems~\cite{kao2009}, while blended losses balance forecast accuracy and decision cost during training~\cite{loke2026}. Robust losses address uncertainty in decision training~\cite{schutte2024}. Statistical analyses establish fast regret rates for plug-in policies under suitable model and margin conditions~\cite{hu2022}, and Mandi et al.~\cite{mandi2020} also initialize decision-focused training from an MSE-trained model.

More directly, Yang et al.~\cite{yang2025} learn decision-focused adjustments around pretrained predictors, including additive offsets. Albert et al.~\cite{albert2025} derive post-estimation adjustments for smooth pricing problems. We examine penalized affine corrections for discrete optimization, focusing on forecast fidelity, decision-equivalent price shifts and the distribution of decision gains. Direct SPO+ and Yang et al.'s bounded multiplicative construction provide the comparators.

The experiments use Energy scheduling and Knapsack benchmarks~\cite{mandi2020,mandi2024}, with predicted prices and profits as objective coefficients. A common price shift preserves optimal Energy schedules, allowing recentering on the statistical model to recover much of SPO+'s forecast accuracy. In Knapsack, shifting profits can change item selection, so recentering may not preserve decisions.

Across the settings examined, corrections attain mean regret close to or below direct SPO+ with smaller aggregate losses against the statistical baseline, even when benefits remain concentrated.

\section{Learning an Explicit Correction}
Given component features $x=(x_1,\ldots,x_d)$ with $x_t\in\R^p$, a forecast $q$ supplies the objective coefficients for a decision in a nonempty compact set $W\subseteq\R^d$. Using fixed tie-breaking, regret measures its extra cost under the true coefficients $c\in\R^d$:
\begin{equation}
 w^*(q)\in\arg\min_{w\in W}q^\top w,\qquad
 \Reg(q,c)=c^\top w^*(q)-c^\top w^*(c).
 \label{eq:regret}
\end{equation}
In Energy, $w$ records consumption by time period; in Knapsack, it records binary item selections. Negating coefficients covers maximization, and $W$ may vary by instance.

Keeping the MSE predictor $m$ fixed provides a statistical reference for the corrected forecast
\begin{equation}
 q_\theta(x)=m(x)+\Delta_\theta(x),\qquad
 \Delta_{\theta,t}(x)=v^\top x_t+b.
 \label{eq:correction}
\end{equation}
Initializing the shared parameters $\theta=(v,b)$ at zero starts training from the statistical forecast. Since $m$ is affine, the correction preserves its function class.

For $N$ training instances, the SPO+ surrogate~\cite{elmachtoub2022,liu2021} promotes decision quality while a quadratic penalty limits average squared displacement:
\begin{align}
 \ell_+(q,c)&=\max_{w\in W}(c-2q)^\top w
                 +2q^\top w^*(c)-c^\top w^*(c),\label{eq:spo}\\
 J_\lambda(\theta)&={\underbrace{\frac1N\sum_{n=1}^N
 \ell_+(q_\theta(x_n),c_n)}_{\Loss(\theta)}}
 +\lambda{\underbrace{\frac1{Nd}\sum_{n=1}^N
 \|\Delta_\theta(x_n)\|_2^2}_{R(\theta)}},\quad\lambda\geq0.
 \label{eq:objective}
\end{align}
The objective is convex in $\theta$. At exact optima, $\lambda>0$ gives unique training corrections, though parameters may not be unique; comparing optimality inequalities shows that increasing $\lambda$ cannot increase $R$. The penalty controls average training displacement, with scale determined by units and loss normalization.

At $\lambda=0$, the correction reparameterizes affine SPO+. If the statistical predictor exactly minimizes training MSE over the same affine model class, the correction penalty equals the increase in training MSE. Penalizing the correction is then equivalent to combining prediction and decision losses. Our predictors are fitted by finite Adam training, so we interpret the penalty more generally as controlling departure from the statistical reference.

We compare this construction with Yang et al.'s bounded multiplicative decision-focused fine-tuning (DFF)~\cite{yang2025}:
$q_t=m_t\{1-\epsilon+2\epsilon\sigma(h_\phi(x_t))\}$,
where $h_\phi$ is affine and $\sigma$ logistic, enforcing $|q_t-m_t|\leq\epsilon|m_t|$. Both heads have nine zero-initialized parameters, but DFF's function class differs and its training is generally nonconvex.

\section{Evaluating Forecasts and Decision Gains}
\subsection{A Decision-Equivalent Forecast Reference}
Every Energy job must be completed, so feasible schedules have fixed total consumption $\mathbf1^\top w=E$. A common price shift can therefore change predicted costs without affecting optimal decisions.

\begin{proposition}
If $\mathbf1^\top w=E$ for all $w\in W$, a common shift $q\mapsto q+s\mathbf1$ preserves the set of optimal solutions and the SPO+ loss. Every SPO+ subgradient $g$ with respect to $q$ satisfies $\mathbf1^\top g=0$.
\end{proposition}
\begin{proof}
The shift adds $sE$ to the decision objective, while the terms $-2sE$ and $2sE$ cancel in~\eqref{eq:spo}. Subgradients are convex combinations of $2\{w^*(c)-\widetilde w\}$ for perturbed optima $\widetilde w$. Both profiles consume $E$.
\end{proof}

With zero exact gradients for intercepts and daily-constant features, the loss leaves the price level unidentified. A shift $s$ changes predicted plan cost by $sE$ without determining total cost error.

To distinguish the level effect from other forecast changes, we report both native errors and errors after recentering each method on the daily mean of its matched statistical predictor:
\begin{equation}
 q^{\mathrm{rc}}=q-\bar q\mathbf1+\bar m\mathbf1,
 \qquad \bar q=d^{-1}\mathbf1^\top q.
 \label{eq:recenter}
\end{equation}
Recentering uses only predictions and preserves the optimal set. We retain saved regrets because a relative mixed-integer programming (MIP) gap can change approximate solutions after shifting.

Centering also clarifies the correction's interpretation: \mbox{$\Delta_{\theta,t}-\bar\Delta_\theta=v^\top(x_t-\bar x)$} removes intercepts and daily-constant features. Knapsack forecasts remain unshifted because a common shift adds $s\sum_iw_i$ to profit and can change selection when cardinalities vary.

\subsection{Benefits, Losses, and Concentration}
Let $r_{h,s,n}$ denote relative regret for method $h$, fit $s$ (split and seed) and test instance $n$: absolute regret divided by the original benchmark's positive optimal objective. For paired gains $g_{h,s,n}=r_{m,s,n}-r_{h,s,n}$ over MSE on $T$ test instances, define
\begin{equation}
 B_{h,s}=\frac1T\sum_n[g_{h,s,n}]_+,\quad
 L_{h,s}=\frac1T\sum_n[-g_{h,s,n}]_+,\quad
 G_{h,s}=B_{h,s}-L_{h,s}.
 \label{eq:accounting}
\end{equation}
Here $[z]_+=\max\{z,0\}$. Gross benefits $B$ and losses $L$ average improvements and deteriorations over all instances, so $G$ is the reduction in mean regret. We average equally over fits and normalize by each setting's mean MSE regret to avoid near-zero individual denominators.

To examine concentration, we rank \mbox{$u_n=g_{h,s,n}\mathbf1\{g_{h,s,n}>10^{-6}\}$} in decreasing order and plot $C_{h,s}(k/T)=\sum_{j=1}^k u_{(j)}/\sum_n u_n$. Curves average fits with positive total benefit. The neutral band removes numerical ties from curves and beneficiary frequencies, while~\eqref{eq:accounting} retains all gains.

\section{Experimental Protocol}
We use the Energy and Knapsack benchmark constructions of Mandi et al.~\cite{mandi2020,mandi2024}. Energy schedules 10, 15, or 20 non-preemptive jobs on 3, 3, or 5 machines over 48 half-hour periods, subject to time windows and resource capacities. Costs cover task energy only. Knapsack selects from 48 items with weights in $\{3,5,7\}$ under capacities of 60, 120, or 180.

All methods use ten matched splits of 789 observations with eight features per component: 550/100/139 for training/validation/test. Scaling and Energy CO$_2$ median imputation use training data only. Both corrections reuse a finite-Adam MSE fit, fitted separately by Knapsack capacity; SPO+ is independently initialized. Decision-trained methods share setting-specific learning rates and select checkpoints by validation mean absolute regret. We compare complete training procedures: Knapsack plateau schedules differ between SPO+/additive and DFF.

We examine $\lambda=3$ for Energy, $\lambda=0.1$ for Knapsack and $\epsilon=0.5$ for DFF, alongside a broader Energy penalty sweep. These operating points were not selected through nested validation. Gurobi solves Energy with a relative gap of $10^{-4}$, while OR-Tools/SCIP solves Knapsack to optimal status. Matched test instances support paired comparisons, although the overlapping splits make comparisons across fits descriptive.

\section{Results}
\subsection{Forecast Fidelity and Mean Regret}
\begin{figure}[!t]
\centering
\includegraphics[width=\textwidth]{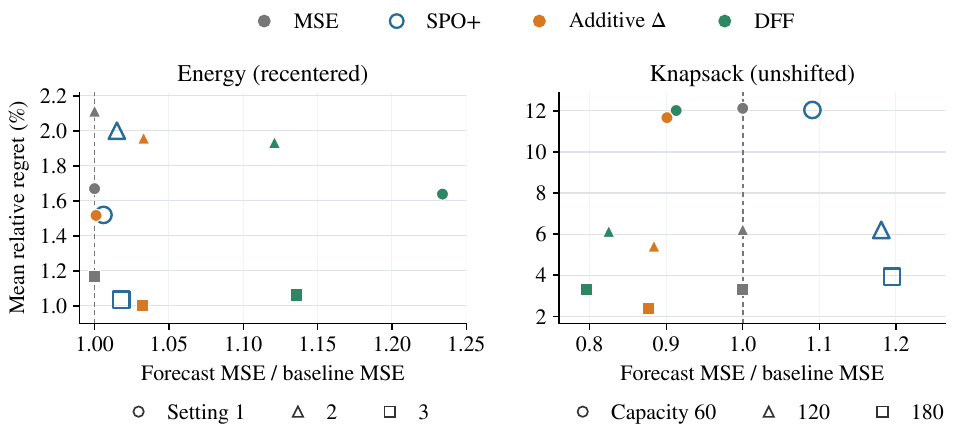}
\caption{Mean relative regret versus forecast MSE ratio to baseline. Energy is recentered, Knapsack unshifted. Colors identify methods; shapes identify settings. Lower and further left is better within each setting; panel scales differ.}
\label{fig:forecast_regret}
\end{figure}

Additive correction retains or improves SPO+'s mean decision quality across the six settings, with forecast MSE close to or below baseline (Figure~\ref{fig:forecast_regret}). In Energy, paired regret differences (additive at $\lambda=3$ minus SPO+) are $-0.004\pm0.060$, $-0.043\pm0.067$ and $-0.033\pm0.129$ percentage points (mean $\pm$ sample standard deviation over ten fits).

Knapsack ratios use our finite-Adam MSE predictor. Exact least squares yields lower mean test MSE than every method but higher mean regret than this reference at each capacity (Appendix~\ref{app:tables}).

\begin{figure}[!htb]
\centering
\includegraphics[width=\textwidth]{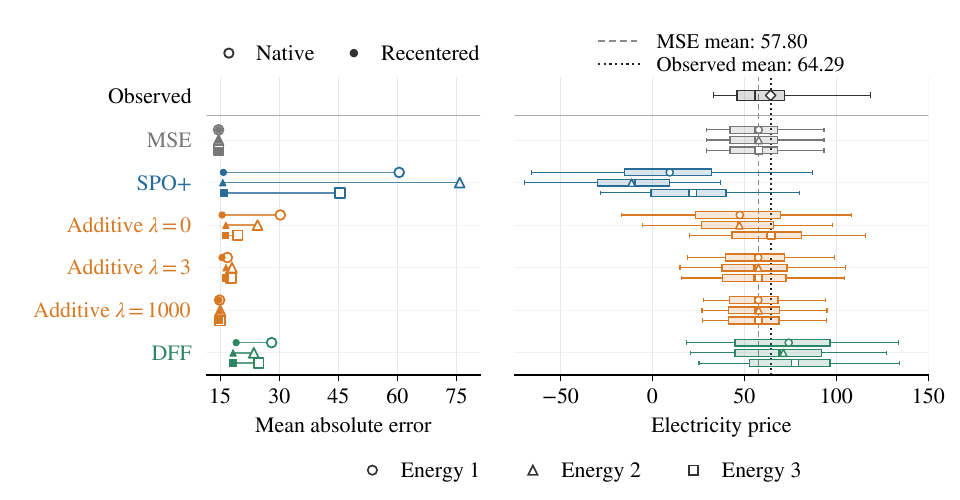}
\caption{Energy MAE (left) and native half-hourly price distributions (right), in original units. MAE averages ten fits before/after recentering. Prices pool test periods equally across fits (top: observed); boxes: middle 50\%; bars: medians; symbols: means; whiskers: 5th--95th percentiles. These are price distributions, not uncertainty intervals.}
\label{fig:energy_prices}
\end{figure}

In Energy, recentering removes much of SPO+'s forecast error (Figure~\ref{fig:energy_prices}). Penalized additive corrections keep native prices close to the statistical reference without postprocessing. That reference underestimates the observed mean price (57.80 versus 64.29); a training-only refit of its daily-constant component raises it to 64.23, preserving exact optimal schedule sets. After recentering, SPO+ has lower MAE than additive at $\lambda=3$ in Energy~2 and~3. DFF further separates the two objectives: at Knapsack capacities 120 and 180, it has lower forecast MSE than additive but higher regret.

\subsection{Retaining Benefits while Reducing Losses}
\begin{figure}[!htb]
\centering
\includegraphics[width=\textwidth]{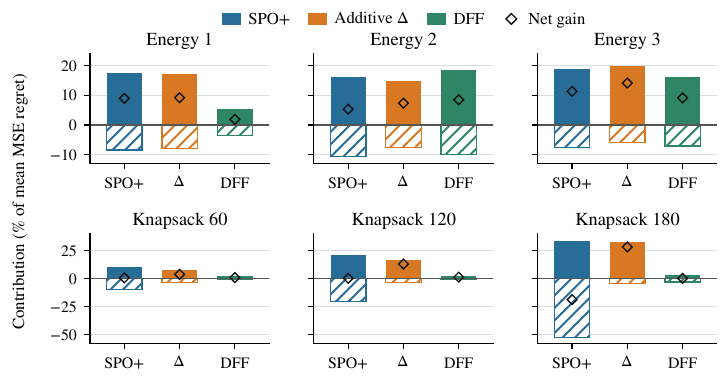}
\caption{Gross benefits (filled), losses (hatched) and net gain (diamonds), relative to mean MSE regret (\%). All instances retained; row scales differ.}
\label{fig:accounting}
\end{figure}

In Energy, additive retains 94--106\% of SPO+'s gross benefit while incurring 71--94\% of its gross loss (Figure~\ref{fig:accounting}).

In Knapsack, losses almost cancel SPO+'s benefits at capacities 60 and 120 and exceed them at 180. Additive retains 70--95\% of those benefits with 64--92\% smaller aggregate losses, lower in 10, 8 and 6 of ten fits, respectively. DFF changes less in both directions, yielding net gains below 1.4\%.

At capacity 180, the largest loss reductions involve two SPO+ fits, while the mean gain over MSE largely reflects recovery of one atypical fit. Appendix~\ref{app:tables} gives the fit-level results.

\subsection{Concentration of the Benefits}
\begin{figure}[!t]
\centering
\includegraphics[width=\textwidth]{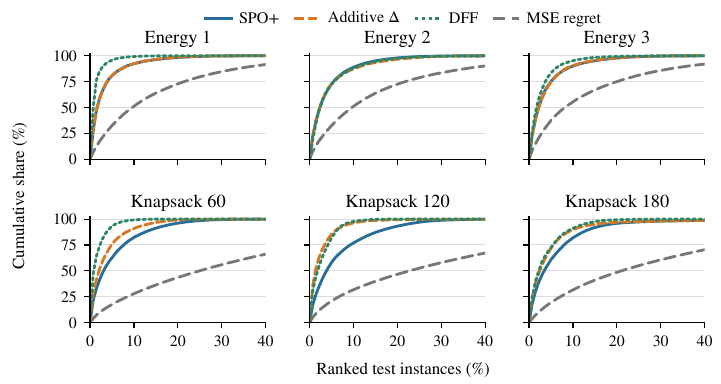}
\caption{Mean concentration of positive gains, ranked per method; dashed: MSE regret. All instances retained, first 40\% shown. Zero-benefit fits omitted: nine curves for DFF at Knapsack 120, ten otherwise.}
\label{fig:concentration}
\end{figure}

In Energy, the top seven instances (about 5\%) account for 33--38\% of MSE regret but 72--96\% of positive gains, ranked separately (Figure~\ref{fig:concentration}). Gains are therefore more concentrated than the ex-post improvement opportunities themselves, with additive and SPO+ closely aligned.

In Knapsack, the seven largest-gain instances (about 5\%) supply 72--85\% of additive benefits, versus 58--63\% for SPO+. Benefits reach 17--22\% of instances for additive and 27--34\% for SPO+. Smaller losses thus coexist with benefits concentrated on fewer instances.

\subsection{Interpreting and Choosing the Correction}
\begin{figure}[!htb]
\centering
\includegraphics[width=\textwidth]{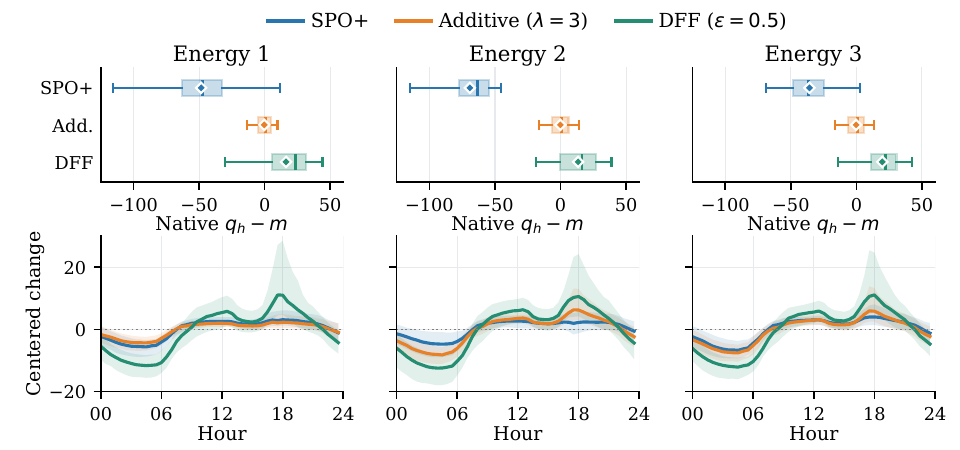}
\caption{Energy forecast changes relative to MSE, in original price units. Top: native differences; boxes show the middle 50\%, bars medians, whiskers 5th--95th percentiles and diamonds means. Bottom: daily-centered median profiles and middle-50\% bands over matched fit-day cases, not confidence intervals.}
\label{fig:interpretation}
\end{figure}

Figure~\ref{fig:interpretation} compares the learned additive correction with the post-hoc differences $q_h-m$ for SPO+ and DFF. Additive's mean adjustment is $-0.28$ to $-0.14$ price units, yet its mean absolute adjustment is 5.8--7.5: positive and negative changes largely cancel. SPO+ shifts prices downward and DFF upward.

The daily-centered median profiles share an overnight discount and evening surcharge, favoring overnight consumption where constraints permit. Additive combines this pattern with a small overall mean shift. Appendix~\ref{app:tables} compares coefficients.

From $\lambda=0$ to 3, native MSE falls by 7.5--56.6\%, with nearly identical recentered errors and regret changes below 0.002 percentage points. At $\lambda=1000$, native MAE approaches MSE's (Figure~\ref{fig:energy_prices}), while mean regret increases to 1.623\%, 2.061\% and 1.125\%, still below the MSE baseline (Table~\ref{tab:main}).

\section{Conclusion}
Explicit corrections allow forecasts to be adapted for optimization while keeping the underlying statistical estimate available for comparison. Across the Energy and Knapsack settings studied, an affine correction attains mean regret close to or below direct SPO+ with smaller aggregate losses against the statistical baseline. The Energy results show how separating common price shifts from within-day adjustments makes their role in scheduling explicit. Knapsack provides a complementary case: changing the prediction level can affect the selected items, so forecast accuracy and decision quality must be assessed together.

Separating benefits from losses clarifies what these improvements mean. Corrections can reduce deterioration without spreading their benefits across more instances; gains remain concentrated in both benchmarks. The penalty gives planners a way to explore how much departure from the statistical forecast they are willing to accept.

\appendix
\section{Detailed Forecast and Regret Results}
\label{app:tables}
\setcounter{figure}{0}
\renewcommand{\thefigure}{A\arabic{figure}}
\setcounter{table}{0}
\renewcommand{\thetable}{A\arabic{table}}
Tables~\ref{tab:main} and~\ref{tab:native} give the values underlying Figures~\ref{fig:forecast_regret} and~\ref{fig:energy_prices}. Energy's diagnostic refits only the MSE reference's intercept and four daily-constant coefficients on training data. Applying the resulting daily shifts to saved additive forecasts preserves exact optimal schedule sets without retraining.

\begin{table}[!htb]
\caption{Mean regret (\%) / forecast MSE ratio to baseline (=1). Energy recentered, Knapsack unshifted; lower is better.}
\label{tab:main}
\centering\small\setlength{\tabcolsep}{4.1pt}
\begin{tabular}{lrrrr}
\toprule
Setting & MSE & SPO+ & Additive & DFF\\
\midrule
Energy 1 & 1.670 / 1.000 & 1.520 / 1.006 & 1.517 / 1.001 & 1.639 / 1.234\\
Energy 2 & 2.114 / 1.000 & 2.001 / 1.015 & 1.959 / 1.033 & 1.934 / 1.121\\
Energy 3 & 1.168 / 1.000 & 1.036 / 1.018 & 1.003 / 1.032 & 1.062 / 1.136\\
\midrule
Knapsack 60 & 12.126 / 1.000 & 12.044 / 1.091 & 11.670 / 0.901 & 12.017 / 0.913\\
Knapsack 120 & 6.219 / 1.000 & 6.204 / 1.181 & 5.412 / 0.884 & 6.137 / 0.825\\
Knapsack 180 & 3.300 / 1.000 & 3.920 / 1.195 & 2.369 / 0.877 & 3.294 / 0.796\\
\bottomrule
\end{tabular}
\end{table}

\begin{table}[!htb]
\caption{Energy MAE, native (N) and recentered (RC), and average predicted price (Price); ten-fit means, original units. Average observed price: 64.29. $\dagger$: posthoc training-only level refit, also used as RC reference; otherwise original MSE reference.}
\label{tab:native}
\centering\small\setlength{\tabcolsep}{2.4pt}
\begin{tabular}{lrrrrrrrrr}
\toprule
& \multicolumn{3}{c}{Energy 1} & \multicolumn{3}{c}{Energy 2} & \multicolumn{3}{c}{Energy 3}\\
\cmidrule(lr){2-4}\cmidrule(lr){5-7}\cmidrule(lr){8-10}
Method & N & RC & Price & N & RC & Price & N & RC & Price\\
\midrule
MSE & 14.59 & 14.59 & 57.80 & 14.59 & 14.59 & 57.80 & 14.59 & 14.59 & 57.80\\
SPO+ & 60.44 & 15.81 & 9.38 & 75.82 & 15.68 & $-11.36$ & 45.41 & 15.89 & 22.02\\
Additive $\lambda=0$ & 30.27 & 15.49 & 47.51 & 24.49 & 16.45 & 47.27 & 19.40 & 16.28 & 64.65\\
Additive $\lambda=3$ & 16.82 & 15.45 & 57.52 & 18.01 & 16.47 & 57.66 & 17.72 & 16.28 & 57.64\\
Additive $\lambda=1000$ & 14.86 & 14.69 & 57.59 & 15.04 & 14.83 & 57.77 & 14.98 & 14.79 & 57.69\\
DFF & 28.06 & 19.06 & 74.09 & 23.55 & 18.27 & 71.21 & 24.76 & 18.26 & 77.56\\
\midrule
MSE$^\dagger$ & 14.70 & 14.70 & 64.23 & 14.70 & 14.70 & 64.23 & 14.70 & 14.70 & 64.23\\
Additive $\lambda=3$$^\dagger$ & 16.60 & 15.25 & 63.95 & 17.59 & 16.02 & 64.09 & 17.31 & 15.84 & 64.06\\
\bottomrule
\end{tabular}
\end{table}

\paragraph{Supporting diagnostics.}
Adam uses 20/35 epochs and batches of 64/128 in Energy/Knapsack.
In the Knapsack diagnostic, exact least squares lowers mean test MSE by 53--74\% but worsens mean regret at each capacity (16.958\%, 11.032\% and 3.459\%, against 12.126\%, 6.219\% and 3.300\%). The existing additive correction has lower regret in all thirty fits; it was trained around the original reference. Knapsack diagnostics use exact dynamic programming, validated against all saved baseline regrets and optimal values.

Fit-level results explain where the largest gains arise. At capacity 180, loss reductions are largest in two SPO+ fits, and the 28.21\% mean gain over MSE also reflects recovery of one atypical MSE fit: regret falls from 11.745\% to 2.384\%, while the other nine average 2.361\% and 2.367\%. Across capacities, additive regret standard deviations are 0.18--0.63 percentage points, versus 0.82--3.43 for SPO+, combining split and seed variation.

\begin{figure}[!htb]
\centering
\includegraphics[width=\textwidth]{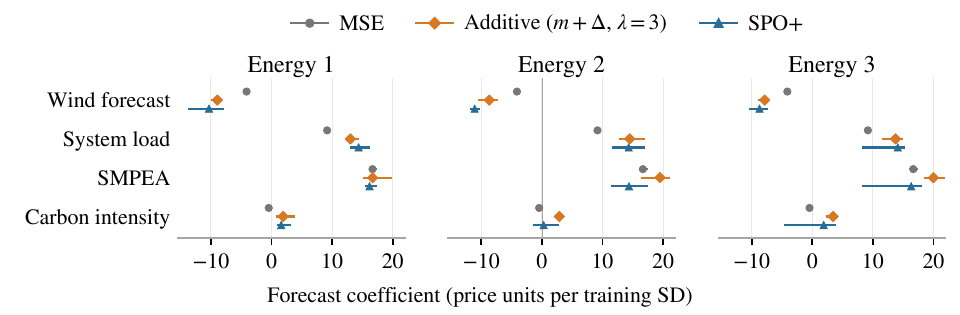}
\caption{Within-day coefficients for MSE, $m+\Delta$ ($\lambda=3$), and SPO+. Markers: means; segments: ten-fit ranges, not confidence intervals. SMPEA: additional price feature.}
\label{fig:coefficients}
\end{figure}

\paragraph{Energy correction coefficients.}
Daily centering leaves four feature effects that describe how forecasts change for scheduling (Figure~\ref{fig:coefficients}): prices decrease for above-average wind and increase for above-average load and carbon intensity. These signs agree across ten fits and six penalties from $10^{-4}$ to 3, while SMPEA effects are less consistent. Direct SPO+ shifts the mean wind and load coefficients in the same directions, by comparable or larger amounts, while producing larger price-level shifts (Figure~\ref{fig:energy_prices}).

For example, the Energy~1 wind correction changes the MSE coefficient from $-4.12$ to $-8.94$ price units per training standard deviation, strengthening the price contrast favoring windy periods. This is a model interpretation, not a causal effect; constraints may still prevent schedule changes.

\end{document}